\documentclass[11pt]{article}

\usepackage[letterpaper,left=1.25in,right=1.25in,top=1in,bottom=1in]{geometry}
\usepackage{amsmath,amssymb,amsthm}
\usepackage{setspace}
\usepackage{microtype}
\usepackage{needspace}
\usepackage{hyperref}
\usepackage{graphicx}
\usepackage{amsfonts}

\allowdisplaybreaks
\newtheorem{theorem}{Theorem}[section]
\newtheorem{conjecture}[theorem]{Conjecture}

\newtheorem{claim}{Claim}[section]
\newcommand{\dich}{\vec{\chi}}

\hypersetup{
  hidelinks,
  pdfauthor={Rong Chen, Xinheng Lin},
  pdftitle={A Counterexample to the Directed Gy\'arf\'as--Sumner Conjecture},
  pdfsubject={Induced oriented trees and the dichromatic number},
  pdfkeywords={Gy\'arf\'as--Sumner conjecture, dichromatic number, oriented trees, triangle-free graphs}
}

\title{A Counterexample to the Directed\\ Gy\'arf\'as--Sumner Conjecture}
\author{Rong Chen\qquad Xinheng Lin \\
\\
Center for Discrete Mathematics,\ \ Fuzhou University\\
Fuzhou,\ \ P.~R. China}
\date{}

\begin{document}

\setlength{\abovedisplayskip}{6pt plus 2pt minus 2pt}
\setlength{\belowdisplayskip}{6pt plus 2pt minus 2pt}
\setlength{\abovedisplayshortskip}{0pt plus 2pt}
\setlength{\belowdisplayshortskip}{3pt plus 2pt minus 1pt}

\maketitle

\begin{abstract}
Aboulker, Charbit and Naserasr conjectured that,
for every oriented forest $T$, there exists a function $f$ such that
every oriented graph $D$ containing no induced copy of $T$ satisfies
$\dich(D)\leq f(\omega(D))$.
We disprove this conjecture. More precisely, we
construct an oriented tree $T$ on $11$ vertices with maximum degree 3 such that, for every
positive integer $k$, there exists an oriented graph $D$ containing no induced~copy~of~$T$ with
$\omega(D)=2$ and $\dich(D)>k$.

\end{abstract}

\footnotetext[1]{

Emails: \href{mailto:rongchen@fzu.edu.cn}{rongchen@fzu.edu.cn (R. Chen)}\\
\phantom{Email: }\href{mailto:2500310007@fzu.edu.cn}{2500310007@fzu.edu.cn (X. Lin), corresponding author.}}

\section{Introduction}

For a graph $G$, we denote its chromatic number by $\chi(G)$ and its clique number by $\omega(G)$.
An \emph{oriented graph} $D$ is obtained from a graph without parallel edges by assigning a
direction to each edge. We denote the underlying graph of $D$ by $U(D)$. Set $\omega(D):=\omega(U(D))$.
The \emph{dichromatic number} $\dich(D)$ of $D$ is
the minimum number of colors needed to color the vertices of $D$
so that no directed cycle is monochromatic.

Gy\'arf\'as~\cite{gyarfas} and Sumner~\cite{sumner} conjectured
that, for every forest $T$, there exists a function $f$ such that
every graph $G$ containing no induced copy of $T$ satisfies
$\chi(G)\leq f(\omega(G))$.
Hodor, Illingworth, Micek and Steiner~\cite{hims} recently proved this conjecture.
Motivated by the Gy\'arf\'as--Sumner conjecture, Aboulker, Charbit
and Naserasr~\cite{acn} proposed the following directed analogue.

\begin{conjecture}[Aboulker--Charbit--Naserasr~\cite{acn}]\label{conj:acn}
For every oriented forest $T$, there exists a function $f$ such that
every oriented graph $D$ containing no induced copy of $T$ satisfies
$\dich(D)\leq f(\omega(D))$.
\end{conjecture}

Results of Chudnovsky, Scott and Seymour~\cite{css} imply that
Conjecture~\ref{conj:acn} holds for every oriented star and for two
of the four nonisomorphic orientations of the path on four vertices.
Cook, Masa\v{r}\'{\i}k, Pilipczuk, Reinald and Souza~\cite{cook} proved the conjecture for
the remaining two orientations.
Aboulker, Aubian, Charbit and Thomass\'e~\cite{aact}
proved that triangle-free oriented graphs with no induced directed
path on six vertices have bounded dichromatic number. For further
work on Conjecture~\ref{conj:acn} and related problems,
see~\cite{aac,chms,ckms,ch,mpr,steiner}.

In this paper, we construct a counterexample to Conjecture~\ref{conj:acn}.

\begin{theorem}\label{thm:main}
There exists an oriented tree $T$ on $11$ vertices with maximum
degree $3$ such that, for every positive integer $k$, there is
an oriented graph $D_k$ containing no induced copy of $T$ and satisfying
\[ \omega(D_k)=2\quad\text{and}\quad\dich(D_k)>k.\]
\end{theorem}

\begin{figure}[htbp]
\begin{center}
\includegraphics[height=4cm,page=1]{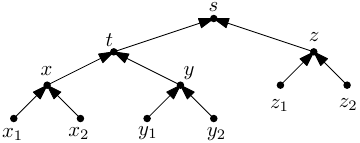}
\caption{The oriented tree $T$ in Theorem~\ref{thm:main}. }
\label{fig:tree}
\end{center}
\end{figure}

\section{Proof of Theorem~\ref{thm:main}}\label{sec:proof}
The {\em girth} of a graph $G$ is the minimum length of a cycle in $G$, and we let it be $\infty$ if $G$ is acyclic.
An oriented graph cannot contain both $u\to v$ and $v\to u$.

\begin{theorem}[Harutyunyan--Mohar~{\cite[Theorem~2.1]{hm}}]\label{lem:initial}
For every integer $k\ge1$, there exists an integer $\Delta$
such that, for every integer $g\geq3$, there is an oriented graph
$D'_k$ with $\dich(D'_k)>k$ whose underlying graph has maximum degree at most
$\Delta$ and girth at least $g$.
\end{theorem}

\begin{proof}[Proof of Theorem~\ref{thm:main}]
Fix a positive integer $k$ and let $\Delta$ be as in
Theorem~\ref{lem:initial}. Put $m:=2^{\Delta^2}$ and apply Theorem \ref{lem:initial}
with $g=3^m+1$ to obtain $D'_k$.

Assign each vertex $v$ in $D'_k$ a label $h(v)\in\{2^i:0\leq i\leq\Delta^2\}$ so
that vertices at distance one or two in $U(D'_k)$ receive distinct labels.
Each vertex has at most $\Delta+\Delta(\Delta-1)=\Delta^2$ other
vertices within distance two. Thus we can assign the labels greedily in any order.

We now construct an oriented graph $D_k$ on $V(D'_k)$. Two vertices
$u,v$ are adjacent in $U(D_k)$ if and only if $h(u)\ne h(v)$ and
$U(D'_k)$ contains an odd walk from $u$ to $v$ of length at most
$3^{|h(u)-h(v)|}$.
Since adjacent vertices of $U(D'_k)$ have distinct labels, every edge
of $U(D'_k)$ is also an edge of $U(D_k)$.
We retain the orientation of every arc of $D'_k$ and orient
each new edge $uv$ from $u$ to $v$ if $h(u)<h(v)$. Since $D'_k$ is a subdigraph
of $D_k$, we have $\dich(D_k)\geq\dich(D'_k)>k$.

\begin{claim}\label{clm:clique}
$\omega(D_k)=2$.
\end{claim}
\begin{proof}
Since $D_k$ contains an arc, $\omega(D_k)\geq2$. Suppose that $U(D_k)$
contains a triangle. By construction, for each edge $uv$ of the triangle,
there is an odd walk from $u$ to $v$ in $U(D'_k)$ of length at most
$3^{|h(u)-h(v)|}\leq 3^{m-1}$.
Joining these three walks in cyclic order gives
a closed odd walk in $U(D'_k)$ of length at most $3\cdot3^{m-1}=3^m$.
Hence, $U(D'_k)$ contains an odd cycle of length at most $3^m$,
contradicting the fact that $U(D'_k)$ has girth at least $3^m+1$.
\end{proof}

Next we show that $D_k$ contains no induced copy of $T$.

\begin{claim}\label{clm:path}
Let $abcd$ be an induced path in $U(D_k)$ such that $h(a)>\max\{h(b),h(c),h(d)\}$.
Then $h(b)\le h(d)$ and $b\to a$ is an arc of $D_k$.
\end{claim}
\begin{proof}
Put $\ell:=h(a)-h(d)$. Since the labels are powers of two, $ 1\leq h(b), h(c), h(d)\leq h(a)/2\leq\ell.$ Thus, $|h(b)-h(c)|\leq\ell-1$ and $|h(c)-h(d)|\leq\ell-1$.
On one hand, by construction of $D_k$, there are odd walks in $U(D'_k)$ from $b$ to $c$
and from $c$ to $d$, each of length at most $3^{\ell-1}$.
On the other hand, since $a$ and $d$ are nonadjacent in $U(D_k)$,
there is no odd walk from $a$ to $d$ in $U(D'_k)$ of length at most
$3^\ell$, so there is no odd walk from $a$ to $b$ in $U(D'_k)$ of length at most $3^{\ell-1}$.
Therefore, $a$ and $b$ are nonadjacent in $U(D'_k)$ and $h(a)-h(b)>\ell-1$, implying that $h(b)\leq h(d)$ and $b\to a$ is an arc of $D_k$.
\end{proof}

For an arc $u\to v$ of $D_k$, we call $u$ an \emph{in-neighbor} of $v$.
\begin{claim}\label{clm:inneighbor}
For every vertex $v$ of $D_k$ and every integer $\ell>h(v)$, at most one
in-neighbor of $v$ has label $\ell$.
\end{claim}
\begin{proof}
Suppose for a contradiction that $u$ and $w$ are two distinct
in-neighbors of $v$ with $h(u)=h(w)=\ell>h(v)$. Since all added arcs
go from smaller to larger labels, both $u\to v$ and $w\to v$ are
arcs of $D'_k$. Thus, $u$ and $w$ are at distance at most two in $U(D'_k)$,
contradicting the choice of $h$.
\end{proof}

Suppose to the contrary that $D_k$ contains an induced copy of $T$ whose vertices are
named as in Figure~\ref{fig:tree}.

\begin{claim}\label{clm:fork}
$h(s)>h(t)>\max\{h(x),h(y)\}$.
\end{claim}
\begin{proof}
Let $r\in\{s,t\}$ and $u,w$ be its two in-neighbors in $T$
with $h(u)\geq h(w)$. Evidently, to prove the claim, it suffices to show that $h(r)>h(u)$. Since $u$ and $r$ are adjacent in $U(D_k)$, we have $h(r)\neq h(u)$.
Suppose to the contrary that $h(r)< h(u)$. Since $h(u)\geq h(w)$, by Claim~\ref{clm:inneighbor}, $h(u)>h(w)$.
Applying Claim~\ref{clm:inneighbor} to $w$ with $\ell=h(u)$, there is one in-neighbor, say $p$, of $w$ in $T$ with $h(p)\ne h(u)$. Moreover, since $h(u)>\max\{h(r),h(w)\}$, either $u$
or $p$ is the unique vertex of maximum label on the induced path $urwp$ in $U(D_k)$.
So $r\to u$ or $w\to p$ is an arc of $D_k$ by Claim~\ref{clm:path}, contradicting the orientation
$u\to r\leftarrow w\leftarrow p$.
\end{proof}

Since Claim~\ref{clm:fork} implies $h(t)>h(x)$,
applying Claim~\ref{clm:inneighbor} to $x$ with $\ell=h(t)$, by symmetry we may assume that $h(x_1)\ne h(t)$.
If $h(x_1)>h(t)$, then $x_1$ has the largest label on the induced path $x_1xty$ in $U(D_k)$ by  Claim~\ref{clm:fork}, so $x\to x_1$ is an arc of $D_k$ by Claim~\ref{clm:path},
a contradiction. Hence, $h(x_1)<h(t)$. Then $s$ has the largest label on the induced path $stxx_1$ in $U(D_k)$, so $h(t)\leq h(x_1)$ by Claim~\ref{clm:path} again, a contradiction. This completes the proof.
\end{proof}

\section{Acknowledgments}
This research was partially supported by a grant from the National
Natural Science Foundation of China (No.~12671400) and a grant from
the Natural Science Foundation of Fujian Province (No.~2025J01486).

\medskip
\noindent\textbf{Statement of AI Use.}
The authors used ChatGPT 6.3 astra to help discover the proof.
The authors refined the idea and rewrote this manuscript.
The same model was also used to proofread this manuscript.
The authors take full responsibility for the content of this paper.

\end{document}